\documentclass[a4paper,11pt]{article}

\usepackage{amsmath,amsthm}
\usepackage{amssymb}
\usepackage{breqn}
\usepackage{enumerate}
\usepackage{graphicx}
\usepackage{bm}
\usepackage{bbm}
\usepackage[affil-it]{authblk}
\usepackage{tabu}
\usepackage{bold-extra}
\usepackage[hang,flushmargin]{footmisc}
\usepackage[driverfallback=dvipdfm]{hyperref}
\usepackage{mathtools}
\usepackage{relsize}
\usepackage{scalerel}
\usepackage{xcolor}
\usepackage{pagecolor}
\usepackage{titlesec}
\usepackage{apptools}
\usepackage{appendix}
\usepackage[mathx]{mathabx}
\usepackage{empheq}
\usepackage[most]{tcolorbox}

\newtcbox{\mymath}[1][]{%
    nobeforeafter, math upper, tcbox raise base,
    enhanced, colframe=blue!30!black,
    colback=blue!30, boxrule=1pt,
    #1}
\tcbset{highlight math style={boxsep=5mm,colback=darkgray!100}}

\DeclareFontFamily{U}{mathx}{}
\DeclareFontSubstitution{U}{mathx}{m}{n}
\DeclareFontShape{U}{mathx}{m}{n}{ <-> mathx10 }{}
\DeclareSymbolFont{mathx}{U}{mathx}{m}{n}

\newtheorem{theorem}{Theorem}

\newtheorem{proposition}[theorem]{Proposition}

\newtheorem{claim}[theorem]{Claim}
\newtheorem*{claim*}{Claim}

\theoremstyle{definition}

\newtheorem{fact}[theorem]{Fact}

\titleformat{\section}[hang]{\scshape\large\bfseries\filcenter}{\S\thesection}{4pt}{}
\titleformat{\subsection}[hang]{\scshape\bfseries}{\thesubsection.}{4pt}{}

\allowdisplaybreaks

\newcommand\id{\mathbbm{1}}	
\newcommand{\tss}[1]{\textsuperscript{#1}}
\newcommand{\on}[1]{
	\operatorname{#1}
}

\newcommand{\se}{
\mathsf{E} 
}

\newcommand{\tightoverset}[2]{
  \mathop{#2}\limits^{\vbox to -.5ex{\kern-1.15ex\hbox{$#1$}\vss}}}

\newcommand\blfootnote[1]{%
  \begingroup
  \renewcommand\thefootnote{}\footnote{#1}%
  \addtocounter{footnote}{-1}%
  \endgroup
}

\renewenvironment{thebibliography}[1]
{
  \begin{oldthebibliography}{#1}
    \setlength{\itemsep}{0em  plus 0.3ex}
    \setlength{\parskip}{0em}
}
{
  \end{oldthebibliography}
}

\newcommand\ssk[1]{
	\substack{#1}
}

\newcommand{\exx}{
  \mathop{
    \mathchoice{\vcenter{\hbox{\larger[4]$\mathbb{E}$}}}
               {\kern0pt\mathbb{E}}
               {\kern0pt\mathbb{E}}
               {\kern0pt\mathbb{E}}
  }\displaylimits
}

\makeatletter
\newcommand*\bcdot{\mathpalette\bigcdot@{0.5}}
\newcommand*\bigcdot@[2]{\mathbin{\vcenter{\hbox{\scalebox{#2}{$\m@th#1\bullet$}}}}}
\makeatother

\makeatletter
\def\blfootnote{\gdef\@thefnmark{}\@footnotetext}
\makeatother

\begin{document}

\begin{center}\Large\noindent{\bfseries{\scshape Inverse theorem for a Kelley-Meka uniformity norm}}\\[24pt]\normalsize\noindent{\scshape James Leng* and Luka Mili\'cevi\'c\tss{\dag}}
\end{center}
\blfootnote{\noindent*\ Stanford University\\
\phantom{*\ }Email: jleng01@stanford.edu\\
\noindent\dag\ Mathematical Institute of the Serbian Academy of Sciences and Arts\\\phantom{\dag\ }Email: luka.milicevic@turing.mi.sanu.ac.rs}

\footnotesize
\begin{changemargin}{1in}{1in}
\centerline{\sc{\textbf{Abstract}}}
\phantom{a}\hspace{12pt}~Given a real-valued function $f$ on an abelian group $G$, its Kelley-Meka norm $\mathsf{U}^{2,r}$ is defined as $\|f \circ f\|_{L^r(G)}^{1/2}$, where $\circ$ stands for the difference convolution. Manipulation of this norm was essential in the Kelley-Meka proof of the quasipolynomial bounds in Roth's theorem on arithmetic progressions.\\
\phantom{a}\hspace{12pt}~We prove an inverse theorem for Kelley-Meka norm $\mathsf{U}^{2,r}$. The proof is combinatorial and the theorem can replace the spectral positivity step in the Kelley-Meka proof.
\end{changemargin}
\normalsize

\section{Introduction}

One of the cornerstones of arithmetic combinatorics is Roth's theorem~\cite{Roth} on arithmetic progressions:

\begin{theorem}[Roth's theorem]
    For each $c > 0$, there exists a sufficiently large $N$ such that, whenever $A \subseteq [N]$ is a set of integers of size at least $c N$, then $A$ contains an arithmetic progression of length 3, i.e. $x, x+d, x+2d$ for some $d > 0$.
\end{theorem}

Roth proved this theorem as an answer to a question of Erd\H{o}s and Tur\'an~\cite{ErdosTuran} concerning the existence of arithmetic progressions in dense sets of integers. In~\cite{KelleyMeka}, Kelley and Meka made a breakthrough and proved quasipolynomial bounds in Roth's theorem, meaning that a set $A \subseteq [N]$ without non-trivial arithmetic progressions of length 3 has size size $|A| \leq \exp(-\log^{\Omega(1)} N)N$.\\
\indent In their proof, Kelley and Meka implicitly introduce the following norm. For a function $f : G \to \mathbb{R}$, we define \textit{Kelley-Meka $\mathsf{U}^{2,r}$ norm} by
\[\|f\|_{\mathsf{U}^{2,r}} = \Big(\exx_{x, x', y_1, \dots, y_r \in G} \prod_{i \in [r]} f(x + y_i) f(x' + y_i)\Big)^{1/2r}.\]
Their argument can be summed up as follows; see also exposition~\cite{BloomSisask} due to Bloom and Sisask:

\begin{itemize}
    \item[\textbf{Step 1.}] Assuming that $A$ has no non-trivial arithmetic progressions, and writing $\beta_A = \frac{|G|}{|A|} \id_A - 1$, inequality $\|\beta_A\|_{\mathsf{U}^{2,r}} \geq \varepsilon$ is deduced for a suitable $r = O(\log \alpha^{-1})$ and some $\varepsilon \geq \Omega(1)$.
    \item[\textbf{Step 2.}] Next, it is shown that the inequality $\|\beta_A\|_{\mathsf{U}^{2,r}} \geq \varepsilon$ implies $\|\mu_A\|_{\mathsf{U}^{2,r'}} \geq 1 + \Omega(\varepsilon)$ for some $r'$ which is slightly larger than $r$, where $\mu_A = \frac{|G|}{|A|}\id_A$. Kelley and Meka named this step \textit{spectral positivity}.
    \item[\textbf{Step 3.}] Starting from inequality $\|\mu_A\|_{\mathsf{U}^{2,r'}} \geq 1 + \Omega(\varepsilon)$, using dependent random choice, in the step called \emph{sifting}, we obtain a set $A'$, of reasonably large density $\alpha'$, such that
    \[\exx_{x, y} \id_S(x)  \id_{A'}(x + y) \id_{A'}(y) \geq (1 + \Omega(1)) {\alpha'}^2,\]
    where $S$ is the set of elements $x$ where the self-difference-convolution $\mu_A \circ \mu_A$ is significantly larger than 1. Note that 1 is the mean of $\mu_A \circ \mu_A$.
    \item[\textbf{Step 4.}] Using almost-periodicity results based on works of Croot and Sisask, and of  Sanders, one obtains a subspace $V$ of small codimension such that
    \[\exx_{x, y \in G, v \in V} \id_S(x + v)  \id_{A'}(x + y) \id_{A'}(y) \geq (1 + \Omega(1)) {\alpha'}^2.\]
    \item[\textbf{Step 5.}] The final step is to turn the conclusions above into an efficient density increment.
\end{itemize}

In this paper, we prove an inverse theorem for the Kelley-Meka $\mathsf{U}^{2,r}$ norm. In particular, the theorem allows us to evade the spectral positivity step and is strong enough to give a deduction of quasipolynomial Roth's theorem. Here is the statement of the inverse theorem. Throughout the paper, $G$ is a finite abelian group of odd order.

\begin{theorem}\label{inversetheoremu2r}
    Suppose that $G$ is a finite abelian group of odd order and that a function $f : G \to \mathbb{R}$ satisfies $\|f\|_{\mathsf{U}^{2,r}} \geq \varepsilon$ and $\|f\|_{L^2} \leq K$ for some $\varepsilon > 0$ and $K \geq 1$. Then one of the following holds.
    \begin{itemize}
        \item[(i)] \textbf{(Norm growth)} For some $s \leq (2r\varepsilon^{-1}  \log(\varepsilon^{-1} K))^{O(1)}$, we have $\|f\|_{\mathsf{U}^{2,s}} \geq 3$.
        \item[(ii)] \textbf{(Spectral structure)} There exists a set $S \subseteq \hat{G}$ of size $(2 r\varepsilon^{-1} \log(\varepsilon^{-1} K) )^{O(1)}$ such that
        \[\sum_{\chi \in \langle S\rangle_{\{-1,0,1\}}} |\hat{f}(\chi)|^2 \geq \Big(\frac{\varepsilon}{2r \log(\varepsilon^{-1} K)}\Big)^{O(1)}.\]
    \end{itemize}
\end{theorem}

\noindent\textbf{Remark.} Note that the inverse theorem for the $\mathsf{U}^2$ norm~\cite{GowU4} can be applied to $f$, but it would give much worse conclusion; it only finds a single character $\chi$ such that $|\hat{f}(\chi)| \geq (\varepsilon/K)^{O(r)}$.\\

The additional power of this theorem stems from the fact that it can be applied to arbitrary real-valued functions, in contrast to arguments in~\cite{KelleyMeka} where the special structure of functions $\mu_A$ and $\beta_A$ plays a crucial role.\\

\noindent\textbf{Brief proof overview.} Supposing that conclusion \textbf{Norm growth} does not hold, after applying Fourier transform and dyadic pigeonholing, we find a set $L \subseteq \hat{G}$ of characters $\chi$ such that $|\hat{f}(\chi)| \approx v$, for some value $v$, whose \textit{higher order energies are tightly controlled}. By energy of order $r$ of the set $L$, we mean the number of additive $r$-tuples in $L$, which is denoted by $\mathsf{E}_r(L)$. The assumptions that $\|f\|_{\mathsf{U}^{2,r}} \geq \varepsilon$ and $\|f\|_{\mathsf{U}^{2,s}} \leq 3$ together imply $L$ has tightly controlled energies, meaning that $\mathsf{E}_{2t}(L) \approx K^{2t}$ for all $r \leq 2t \leq s$ for some value $K$. The rest of the argument is a study of such sets.\\
\indent From that point, the proof is entirely combinatorial. The main idea is to study \textit{arithmetically rich} sequences of elements in an abelian group, meaning that they have many subsequences with zero sums, for which we rely on the Sauer-Shelah lemma~\cite{SSlemma1, SSlemma2} on existence of a large shattered set by a family of sets (also known as the VC dimension~\cite{VCdimension}).\\
\indent Finally, in a future work~\cite{TightControl2}, we shall use different methods to study the sets $L$ which have tightly controlled energy $\mathsf{E}_{2t}(L)$, but in shorter ranges of $t$, which results in additional possibilities for the structure of such sets.\\

\noindent\textbf{Relationship with Roth's theorem.} Let us sketch how Theorem~\ref{inversetheoremu2r} can be used to give a proof of quasipolynomial Roth's theorem without the spectral positivity step. Let $G = \mathbb{F}_p^n$ be a finite vector space for the sake of simplicity.\\

\begin{proof}[Sketch.]
    Let $A \subseteq G$ be a set of density $\alpha$ wihtout non-trivial arithmetic progressions. By \textbf{Step 1}, we have $\|\beta_A\|_{\mathsf{U}^{2,r}} \geq \varepsilon$ for a suitable $r = O(\log \alpha^{-1})$ and some $\varepsilon \geq \Omega(1)$. Instead of the spectral positivity, apply Theorem~\ref{inversetheoremu2r}.\\
    \indent If we get the first outcome, there exists $s \leq (2r\varepsilon^{-1}  \log(\varepsilon^{-1} K))^{O(1)}$ such that $\|\beta_A\|_{\mathsf{U}^{2,s}} \geq 3$. By triangle inequality, $\|\mu_A\|_{\mathsf{U}^{2,s}} \geq 3$, and we may proceed to \textbf{Step 3} to complete the proof.\\
    \indent If we get the second outcome, we get a subspace $W$ of dimension at most $(2 r\varepsilon^{-1} \log(\varepsilon^{-1} K) )^{O(1)}$ and some $\varepsilon' \geq \Big(\frac{\varepsilon}{2r \log(\varepsilon^{-1} K)}\Big)^{O(1)}$ such that
    \[\sum_{\chi \in W} |\hat{\beta_A}(\chi)|^2 \geq \varepsilon'.\]
    Thus
    \begin{align*}\varepsilon' \leq &\sum_{\chi \in \hat{G}} \id_{W}(\chi) \widehat{\beta_A \circ \beta_A}(\chi) = \exx_{x \in G} \mu_{W^\perp}(x)\beta_A \circ \beta_A(x) = \exx_{x \in G} \mu_{W^\perp}(x)\Big(\mu_A \circ \mu_A(x) - 1\Big)\\
    = &\Big(\exx_{x \in G} \mu_{W^\perp}(x)\mu_A \circ \mu_A(x)\Big) - 1,\end{align*}
    giving
    \[\exx_{x \in G} \mu_{W^\perp}(x)\mu_A \circ \mu_A(x) \geq 1 + \varepsilon'.\]

    This gives a density increment $(1+\varepsilon')\alpha$ on a coset of a subspace of small dimension.\\

    The procedure terminates in $O(\log^{O(1)}(\alpha^{-1}))$ steps, and each time we pass to a subspace of codimension $O(\log^{O(1)}(\alpha^{-1}))$, giving the final quasipolynomial bounds.
\end{proof}

\noindent\textbf{Acknowledgements.} L. M. was supported by the Ministry of Science, Technological Development and Innovation of the Republic of Serbia through the Mathematical Institute of the Serbian Academy of Sciences and Arts, and by the Science Fund of the Republic of Serbia, Grant No.\ 11143, \textit{Approximate Algebraic Structures of Higher Order: Theory, Quantitative Aspects and Applications} - A-PLUS.\\

\noindent\textbf{Declaration of AI use.} No AI was used in the idea generation, nor document creation.

\section{Inverse theorem for $\mathsf{U}^{2,r}$ norm}

The way Theorem~\ref{inversetheoremu2r} is proved is by studying higher order energies of the large spectrum of the function $f$. Essentially, we turn the control over the Kelley-Meka norms into control over the growth of higher energies of the spectrum. After a double-counting argument, we reduce the problem to a study of sequences of elements in $G$, which have many subsequences adding to 0. We begin the work by turning attention to such sequences.\\

We use shorthand for sequences $x_{[r]}$ in place of $(x_1, \dots, x_r)$. We use a slightly nonstandard notion of additive $r$-tuple, to mean $x_{[r]}$ such that $x_1 + \dots + x_r = 0$. Since the spectrum is symmetric, this makes almost no difference.

\subsection{Arithmetically rich sequences}

In this subsection, we study arithmetically rich sequences, which are additive tuples whose many subseqences are additive tuples themselves.\\

We need a preliminary technical lemma on entropy bounds for binomial coefficients. Let $h(x) = x \log_2 x^{-1} + (1- x) \log_2(1-x)^{-1}$ be the binary entropy function and let $H^n_R = \{A \subseteq [n] : |A| \leq R\}$ be the Hamming ball of radius $R$ in $\mathcal{P}n$ around the empty set.

\begin{fact}\label{entropybound} The binary entropy function $h$ is concave on $[0,1]$, it attains maximum $h(0.5) = 1$, and $h(0.49) < 0.9999$ and $h(1/16) < 0.34$.\\
    \indent Let $n \geq k$ be natural numbers. Then
    \[\binom{n}{k} \leq 2^{n h(k/n)}\]
    and, for $R \leq n/2$,
    \[|H^n_R| \leq 2^{n (h(R/n) + o_{n \to \infty}(1))}.\]
\end{fact}

We show that additively rich sequences of length $2r$ have all their members in the span of $(2 - \Omega(1))r$ elements.

\begin{proposition}[Additively rich tuples]\label{richtuples}
    There exists an absolute constant $r_0$ such that the following holds for all $r \geq r_0$. Let $\varepsilon_0 = 10^{-4}$.\\
    \indent Let $x_{[2r]}$ be an additive $2r$-tuple such that $2^{(2 - \varepsilon_0)r}$ subsets $I \subseteq [2r]$ satisfy $\sum_{i \in I} x_i = 0$. Then there exist disjoint subsets $J_1$ and $J_2$ of $[2r]$ such that 
    \begin{itemize}
        \item[\textbf{(i)}] $|J_1 \cup J_2| \leq \frac{31}{16}r$,
        \item[\textbf{(ii)}] $x_1, \dots, x_{2r} \in \langle x_i : i \in J_1 \cup J_2\rangle_{\{-1, 0,1\}}$, and
        \item[\textbf{(iii)}] $\sum_{i \in J_1} x_i + 2 \sum_{i \in J_2} x_i = 0$.
    \end{itemize}
\end{proposition}

\begin{proof}
    Let $\mathcal{F}$ be the collection of subsets $I$ such that $\sum_{i \in I} x_i = 0$. We perform a short calculation to show that $|\mathcal{F}| > \sum_{\ell = 0}^k \binom{2r}{\ell}$ for $k = 0.98 r$. Note that 
    \[\sum_{\ell = 0}^k \binom{2r}{\ell} = |H^{2r}_k| \leq 2^{2r (h(0.49) + o_{r \to \infty}(1))}\]
    where we used the entropic bound on the Hamming ball from Fact~\ref{entropybound} in the second inequality. Fact~\ref{entropybound} provides us with a bound on $h(0.49)$, so, for sufficiently large $r$, we get
    \[\sum_{\ell = 0}^k \binom{2r}{\ell} < 2^{1.9998r} \leq |\mathcal{F}|.\]
     
    \indent By the Sauer-Shelah lemma, there exists a set $T$ of size $k$, shattered by $\mathcal{F}$. Without loss of generality $T = [k]$ and so there are sets $I_1, \dots, I_k \in \mathcal{F}$ such that $I_i \cap [k] = \{i\}$. Let $J_0 = [k + 1, 2r]$. Trivially, we have $x_{k+1}, \dots, x_{2r} \in \langle x_i : i \in J_0\rangle_{\{-1, 0,1\}}$ as we chose $J_0$ to be $[k + 1, 2r]$. On the other hand, for $i \in [k]$, we have $I_i \in \mathcal{F}$ so $x_i = -\sum_{j \in I_i \setminus \{i\}} x_j$. But $I_i \setminus \{i\} \subseteq [k+1, 2r]$. Thus
    \[x_1, \dots, x_{2r} \in \langle x_i : i \in J_0\rangle_{\{-1, 0,1\}}.\]
    Hence, property \textbf{(ii)} will follow, provided we find $J_1$ and $J_2$ with $J_0 \subseteq J_1 \cup J_2$.\\
    
    \indent Let us consider the family $\mathcal{F}$ one more time. For a subset $S \subseteq J_0$, let $\mathcal{F}_S$ be the collection of subsets of $[k]$ whose union with $S$ gives an additive subsequence, namely $\mathcal{F}_S = \{I \subseteq [k]: I \cup S \in \mathcal{F}\}$. By the pigeonhole principle, there exists $S$ with 
    \[|\mathcal{F}_S| \geq 2^{-|J_0|} |\mathcal{F}| \geq 2^{(2 - \varepsilon_0)r - 1.02r} = 2^{(0.98 - \varepsilon_0)r}.\] 
    
    Observe that $|\mathcal{F}_S|$ is larger than the Hamming ball of radius $r/8$. Namely, by Lemma~\ref{entropybound} we have
    \[|H^{2r}_{r/8}| \leq 2^{2r (h(1/16) + o_{r \to \infty}(1))} < 2^{2r (h(1/16) + o_{r \to \infty}(1))} < 2^{(0.68 + o_{r \to \infty}(1))r} \]
    which is indeed smaller than $|\mathcal{F}_S|$ for sufficiently large $r$.
    
    We use this information to deduce that there are $A, B \in \mathcal{F}_S$ with $|A \Delta B| \geq \frac{1}{8}r$. Suppose, on the contrary, that there are no such two sets in $\mathcal{F}_S$. If we take an arbitrary $A$, then we get
    \[\mathcal{F}_S \subseteq \{A \Delta X : X \in H^{2r}_{r/8}\}\]
    which implies $|\mathcal{F}_S| \leq |H^{2r}_{r/8}|$ and gives a contradiction.\\
    
    Thus, without loss of generality, $|A \setminus B| \geq \frac{1}{16}r$. Hence, as $A, B \subseteq [k]$ and $A \cup S, B \cup S \in \mathcal{F}$, we obtain
    \[\sum_{i \in A \setminus B} x_i - \sum_{i \in B \setminus A} x_i = \sum_{i \in A \cup S} x_i - \sum_{i \in B \cup S} x_i = 0.\]
    Since $\sum_{i \in [2r]} x_i = 0$, we get
    \[\sum_{i \notin A \Delta B} x_i +2 \sum_{i \in B \setminus A} x_i = 0.\]
    Set $J_1 = (A \Delta B)^c$, which contains $J_0$, and $J_2 = B \setminus A$, and note that $|J_1 \cup J_2| \leq 2r - |A \setminus B|$.
\end{proof}

\subsection{Sets with tightly controlled energy}

We define $\se_r(\Delta) = |\{(x_1, \dots, x_r) \in \Delta^r : x_1 + \dots + x_r = 0\}|$ for a symmetric set $\Delta$. This seems slightly different from the traditional definition, but it turns out that it is equivalent in the case of symmetric sets, as the map
\[x_{[2r]} \mapsto (x_{[r]}, -x_{[r + 1, 2r]})\]
is a bijection between usual and symmetric notions of additive $2r$-tuples.

\begin{theorem}\label{longtermstructure} Let $\varepsilon_0 = 10^{-5}$. Let $c, C, K$ be positive reals. Let $\Delta \subseteq G \setminus \{0\}$ be a symmetric set such that $(cK)^{2r} \leq \se_{2r}(\Delta) \leq (CK)^{2r}$ for all $r \in [r_0, s_0]$ for some $s_0 \geq r_0 \,(c^{-1} C)^{100 \varepsilon_0^{-1}}$. Then there exist elements $a_1, \dots, a_m \in \Delta$, for $m \leq s_0$, such that $|\Delta \cap \langle a_1, \dots, a_m \rangle_{\{-1, 0,1\}}| \geq (c C^{-1} /8)^{32} K$.
\end{theorem}

\begin{proof}
    We begin the proof by considering the relationship between energies $\se_r(\Delta)$ and $\se_{2r}(\Delta)$ for various choices of $r$. Write $t_0 = 2^{-k}s_0$ where $k = 100\varepsilon_0^{-1} \log_2 (c^{-1} C)$. We claim that there exists $r \in [t_0, s_0]$ such that
    \begin{equation}\label{verytightenergyIneq}\se_{2r}(\Delta) \leq 2^{\varepsilon_0 r}  \se_{r}(\Delta)^2.\end{equation}

    Note that we have the trivial bound in the opposite direction, namely that $\se_{2r}(\Delta) \geq \se_{r}(\Delta)^2$, which follows from simply concatenating two additive $r$-tuples. Hence, we are looking for $r$ for which this inequality is nearly sharp.\\
    
    Assuming the contrary, we prove by induction on $i \geq 1$ that 
    \[\se_{2^i t_0}(\Delta) \geq 2^{\varepsilon_0\, i\, 2^{i-1} t_0} \se_{t_0}(\Delta)^{2^i}.\]
    Let us draw reader's attention to the additional factor $i$ in the exponent of 2 above, as it will give us the crucial gain.\\

    The base case $i = 1$ holds by assumption~\eqref{verytightenergyIneq} for $r = t_0$. Suppose that the claim holds form some $i \geq 1.$ Then, by induction hypothesis in the second inequality
    \[\se_{2 \cdot 2^i t_0}(\Delta) \geq 2^{\varepsilon_0 2^i t_0} \se_{2^i t_0}(\Delta)^2 \geq 2^{\varepsilon_0 2^i t_0} \cdot 2^{\varepsilon_0\,i\, 2^i t_0} \se_{t_0}(\Delta)^{2^{i + 1}} = 2^{\varepsilon_0\,(i + 1)\, 2^i t_0} \se_{t_0}(\Delta)^{2^{i + 1}},\]
    as claimed.\\

    However, recalling that $t_0 = 2^{-k}s_0$, we have 
    \[(CK)^{s_0} \geq \se_{s_0}(\Delta) \geq 2^{\varepsilon_0 k 2^{k-1} t_0} \se_{t_0}(\Delta)^{2^k} \geq 2^{\varepsilon_0\, k\, s_0 / 2} (cK)^{s_0},\]

    hence $\log_2 (c^{-1}C) \geq \varepsilon_0 k / 2$, which is a contradiction. \\

    We may thus assume that for some $r \in [r_0, s_0]$ we have
    \begin{equation}\label{99percenttheorem}\se_{2r}(\Delta) \leq 2^{\varepsilon_0 r} \se_{r}(\Delta)^2.\end{equation}

    \noindent\textbf{Double-counting argument.} Recall that $\Delta$ is symmetric and that, under our convention, the energy counts tuples adding up to 0. Our next goal is to find many additive $2r$-tuples which are rich in additive sub-$r$-tuples.

    \begin{claim}
        We have at least $2^{-3\varepsilon_0 r}E_{2r}(\Delta)$ additive $2r$-tuples $x_{[2r]} \in \Delta^{2r}$ such that $x_1 + \dots + x_{2r} = 0$ and $\sum_{i \in I} x_i = 0$ holds for at least $2^{(2 - 3\varepsilon_0)r}$ subsets $I \subseteq [2r]$.
    \end{claim}

    \begin{proof}
        Let us count the pairs $(x_{[2r]}, i_{[2r]})$ where $x_{[2r]}$ is an additive $2r$-tuple and $i_1, \dots, i_{2r}$ is a permutation of $[2r]$ such that $x_{i_1} + \dots + x_{i_r} = 0$.\\

        We first show that there are at least $(2r)! \se_r(\Delta)^2$ such pairs. Let $A \subseteq \Delta^r$ be the set of all additive $r$-tuples in $\Delta$. Take any permutation $i_{[2r]}$ of the set $[2r]$.\\
        \indent Let us construct an injective map $X : A^2 \to \Delta^{2r}$ such that $x = X(a, b)$ is an additive $2r$-tuple with $x_{i_1} + \dots + x_{i_r} = 0$. Due to injectivity, this construction will then imply that there are at least $|A|^2 = \se_r(\Delta)^2$ desired pairs for the given permutation.\\
        \indent Take any $a, b \in A$, therefore $a_1 + \dots + a_r = b_1 + \dots + b_r = 0$. Viewing the permutation $i$ as a map $i : [2r] \to [2r]$, define $x_{[2r]}$ by $x_{j} = a_{i^{-1}(j)}$ when $i^{-1}(j) \leq r$ and $x_{j} = b_{i^{-1}(j) - r}$ when $i^{-1}(j) \geq r + 1$. As $i^{-1}(i_j) = j$, we have 
        \[x_{i_1} + \dots + x_{i_r} = a_1 + \dots + a_r = 0\]
        and also
        \[x_1 + \dots + x_{2r} = a_1 + \dots + a_r + b_1 + \dots + b_r = 0.\]
        We check that $X$ is injective. Namely, if $X(a,b) = X(a' ,b')$, then we have $a_{i^{-1}(j)} = x_{j} = a'_{i^{-1}(j)}$ when $i^{-1}(j) \leq r$, thus $a = a'$. Similarly, we deduce that $b = b'$, proving injectivity and thus the obtaining $(2r)! \se_r(\Delta)^2$ described pairs.\\

        On the other hand, trivially, every additive $2r$-tuple $x_{[2r]}$ can be in at most $(2r)!$ such pairs. For each additive $2r$-tuple $x_{[2r]}$, write $\pi(x_{[2r]})$ for the number of pairs that $x_{[2r]}$ participates in. Let $X$ be the collection of those additive $2r$-tuples such that $\pi(x_{[2r]}) \geq 2^{-2\varepsilon_0r-1} (2r)!$ pairs. Then
        \[\sum_{\ssk{x_{[2r]} \notin X,\\x_{[2r]}\text{ add. }2r\text{-tuple}}}\pi(x_{[2r]}) \leq 2^{-2\varepsilon_0r-1} (2r)! \se_{2r}(\Delta) < \frac{1}{2} (2r)! \se_r(\Delta)^2,\]
        so at least half of the pairs come from additive $2r$-tuples in $X$. Since $\pi(x_{[2r]}) \leq (2r)!$ always holds, we get $|X| \geq \frac{1}{2} E_r(\Delta)^2$.\\ 

         Finally, fix $x \in X$. Note that each subset $I \subseteq [2r]$ of size $r$ with $\sum_{i \in I} x_i = 0$ gives $(r!)^2$ permutations paired with $x$ (these are permutations in $\on{Sym}_{[2r]}$ that map $[r]$ to $I$). Hence, the number of desired subsets is at least $2^{-2\varepsilon_0r-1} \frac{(2r)!}{r!^2} \geq 2^{(2 - 3\varepsilon_0)r}$, for sufficiently large $r$ in terms of $\varepsilon_0$, as required.
    \end{proof}

    Hence, we need to understand the structure of additive $2r$-tuples rich in additive sub-tuples. Let $X$ be the set of additive $2r$-tuples produced by the claim above. Proposition~\ref{richtuples} applies to every $x_{[2r]} \in X$. Hence, we get at least $|X|$-many triples $(x_{[2r]}, J_1, J_2)$ with the properties \textbf{(i)}-\textbf{(iii)} described in the lemma. By pigeonhole principle, we may find sets $J_1, J_2$ that participate in at least $2^{-5r}\se_{2r}(\Delta)$ of such triples. Without loss of generality $J_1 = [k], J_2 = [k + 1, \ell]$ for some $\ell \leq \frac{31}{16}r$. Let $X'$ be the set of $x_{[2r]} \in X$ that witness $J_1, J_2$.\\

    Let us now reorganize $x_{[2r]} \in X'$ as $(a_{[k]}, b_{[k + 1, \ell]}, x_{[\ell + 1, 2r]})$. Hence,
    \[a_1, \dots, a_k, b_{k+1}, \dots, b_\ell, x_{\ell + 1}, \dots, x_{2r} \in \langle a_1, \dots, b_\ell \rangle_{\{-1, 0 ,1\}}\]
    and 
    \[\sum_{i \in [k]} a_i + 2 \sum_{j \in [k +1, \ell]} b_j = 0.\]

\vspace{\baselineskip}

    We now count the possible choices of $(a_{[k]}, b_{[k + 1, \ell]})$ in $\Delta$ satisfying the linear combination above. This is 
    \begin{align*}\sum_{a_1, \dots, b_\ell \in \Delta} \id\Big(\sum_{i \in [k]} a_i + 2 \sum_{j \in [k +1, \ell]} b_j = 0\Big) = &\sum_{v\in G} \Big(\sum_{a_1, \dots, a_k\in \Delta} \id\Big(\sum_{i \in [k]} a_i = v\Big)\Big) \\
    &\hspace{2cm}\Big(\sum_{b_{k+1}, \dots, b_\ell\in \Delta} \id\Big(\sum_{j \in [k + 1, \ell]} b_j = -2^{-1} v\Big)\Big)\,\end{align*}
    where we used the fact that $G$ has odd order so that $2^{-1}v$ exists. By Cauchy-Schwarz inequality, the expression above is at most
    \[\sqrt{\sum_{v\in G} \Big(\sum_{a_1, \dots, a_k\in \Delta} \id\Big(\sum_{i \in [k]} a_i = v\Big)\Big)^2}\,\sqrt{\sum_{v\in G} \Big(\sum_{b_{k+1}, \dots, b_\ell\in \Delta} \id\Big(\sum_{j \in [k+1,\ell]} b_i = -2^{-1} v\Big)\Big)^2},\]
    which is $\sqrt{\mathsf{E}_{2k}(\Delta) \mathsf{E}_{2\ell - 2k}(\Delta)} \leq (CK)^{\ell}$. (Here we use $\se_m^{1/m} \leq \se_{n}^{1/n}$, which holds for all $m \leq n$, and follows from $L^p$ monotonicity applied to the inverse Fourier transform.)\\

    By pigeonhole principle, there are $a_{[k]}, b_{[\ell]}$ with at least $(CK)^{-\ell}2^{-5r}\se_{2r}(\Delta)$ choices of $x_{[\ell + 1, 2r]}$ completing a $2r$-tuple in $X'$. Let $S = \langle a_1, \dots, b_\ell \rangle_{\{-1, 0 ,1\}}$. The number of choices of $x_{[\ell + 1, 2r]}$ that satisfy property \textbf{(ii)} is at most $|\Delta \cap S|^{2r - \ell}$. Hence
    \[|\Delta \cap S|^{2r - \ell} \geq (CK)^{-\ell}2^{-5r}\se_{2r}(\Delta) \geq (CK)^{-\ell}2^{-5r} (cK)^{2r}.\]
    Since $2r - \ell \geq r / 16$, we get 
    \[|\Delta \cap S| \geq  \Big(C^{-\ell}2^{-5r} c^{2r} K^{2r - \ell}\Big)^{1/(2r - \ell)} \geq C^{-\ell / (2r - \ell)} (c/8)^{2r / (2r - \ell)}  K \geq (c C^{-1} /8)^{32} K,\]
    completing the proof.
\end{proof}

\subsection{Proof of the inverse theorem}

In this subsection, we prove Theorem~\ref{inversetheoremu2r}.

\begin{proof}[Proof of Theorem~\ref{inversetheoremu2r}]
    Assume without loss of generality that $r$ is even. Thus, 
    \begin{align*}
        \varepsilon^{2r} \leq &\|f\|_{\mathsf{U}^{2,r}}^{2r} = \exx_x f \circ f(x)^{r}  = \exx_x \Big|\sum_{\chi \in \hat{G}} |\hat{f}(\chi)|^2 \on{e}(\chi(x))\Big|^{r}\\
        =& \exx_{x \in G}\sum_{\chi_1, \dots, \chi_r \in \hat{G}} |\hat{f}(\chi_1)|^2 \cdots |\hat{f}(\chi_r)|^2 \on{e}(\chi_1(x) - \chi_2(x) + \dots - \chi_r(x))\\
        = &\sum_{\chi_1, \dots, \chi_r \in \hat{G}} \id\Big(\sum_{i \in [r]} (-1)^i \chi_i = 0\Big) |\hat{f}(\chi_1)|^2 \cdots |\hat{f}(\chi_r)|^2.
    \end{align*}

    Note that we may restrict the above sum to the set of characters $\chi$ such that $|\hat{f}(\chi)| \geq \frac{\varepsilon^r}{4r} K^{-r}$. Indeed, the contribution in the above sum when the character $\chi_1$ does not satisfy this bound is at most
    \[\frac{\varepsilon^{2r}}{4r} K^{-2r} \sum_{\chi_2, \dots, \chi_r \in \hat{G}} |\hat{f}(\chi_2)|^2 \cdots |\hat{f}(\chi_r)|^2 \leq \frac{\varepsilon^{2r}}{4r} K^{-2r} \|f\|_{L^2}^{2r} \leq \frac{\varepsilon^{2r}}{4r}.\]
    Also, since $\|f\|_{L^2} \leq K$, we have $\|\hat{f}\|_{\infty} \leq K$. \\

    \noindent\textbf{Dyadic pigeonholing.} Split the relevant Fourier coefficients into sets $L_i = \{\chi: 2^{-i - 1} K < |\hat{f}(\chi)| \leq 2^{-i} K\}$, for $i \in [0, \ell]$, where $\ell = \log_2(4r \varepsilon^{-r} K^{r + 1}) = O(r \log(\varepsilon^{-1} K))$. Hence,

    \begin{align*}
        \frac{1}{2}\varepsilon^{2r} \leq &\sum_{\chi_1, \dots, \chi_r \in \cup_{i \in [0, \ell]} L_i} \id\Big(\sum_{i \in [r]} (-1)^i \chi_i = 0\Big) |\hat{f}(\chi_1)|^2 \cdots |\hat{f}(\chi_r)|^2\\
        = & \sum_{i_1, \dots, i_r \in [0, \ell]} \sum_{\chi_1 \in L_{i_1}, \dots, \chi_r \in L_{i_r} } \id\Big(\sum_{i \in [r]} (-1)^i \chi_i = 0\Big) |\hat{f}(\chi_1)|^2 \cdots |\hat{f}(\chi_r)|^2.
    \end{align*}

    By the pigeonhole principle, there are choices of $i_1, \dots, i_r \in [0, \ell]$ such that

    \[\frac{\varepsilon^{2r}}{2(\ell + 1)^r}  \leq \sum_{\chi_1 \in L_{i_1}, \dots, \chi_r \in L_{i_r} } \id\Big(\sum_{i \in [r]} (-1)^i \chi_i = 0\Big) |\hat{f}(\chi_1)|^2 \cdots |\hat{f}(\chi_r)|^2.\]

    We now use H\"older's inequality to pass to a single $L_i$. Namely, the expression above equals

    \[\exx_{x \in G} \sum_{\chi_1, \dots, \chi_{r} \in \hat{G}} \id(\chi_1 \in L_{i_1}) |\hat{f}(\chi_1)|^2 \on{e}(\chi_1(x)) \id(\chi_2 \in L_{i_2}) |\hat{f}(\chi_2)|^2 \on{e}(-\chi_2(x)) \dots \id(\chi_r \in L_{i_r}) |\hat{f}(\chi_r)|^2 \on{e}(-\chi_r(x)).\]

    Defining temporarily $g_j(x) = \sum_{\chi \in L_{i_j}} |\hat{f}(\chi)|^2 \on{e}((-1)^{j + 1}\chi(x))$, we have
    \[\frac{\varepsilon^r}{2(\ell + 1)^r}  \leq \Big| \exx_x g_1(x) g_2(x) \dots g_r(x)\Big|,\]
    which is at most $\|g_1\|_{L^r} \cdots \|g_r\|_{L^r}$, by H\"older's inequality. In particular, there is some $j \in [r]$ with $\|g_j\|_{L^r}^r \geq \frac{\varepsilon^r}{2(\ell + 1)^r} $. Expanding the $L^r$ norm and writing $L = L_{i_j}$, we get
    \begin{align*}\frac{\varepsilon^r}{2(\ell + 1)^r} \leq &\exx_{x \in G} \sum_{\chi_1, \dots, \chi_r \in L} \on{e}(\chi_1(x) - \chi_2(x) + \dots - \chi_r(x)) |\hat{f}(\chi_1)|^2 \cdots |\hat{f}(\chi_r)|^2\\
    = &\sum_{\chi_1, \dots, \chi_r \in L} \id(\chi_1 - \chi_2 + \dots - \chi_r = 0)|\hat{f}(\chi_1)|^2 \cdots |\hat{f}(\chi_r)|^2.\end{align*}

    Let $v$ be the value defining $L$, i.e. $|\hat{f}\chi| \in [v, 2v]$ when $\chi \in L$. In particular, we have
    \[\se_r(L) \geq \frac{\varepsilon^{2r}}{2(4\ell + 4)^r} v^{-2r}.\]

    Let us now establish an upper bound on energies of $L$. Take $s = (100 \ell \varepsilon^{-1})^{10^{7}} r$, which is even without loss of generality. We claim that $\se_s(L) \leq 9^sv^{-2s}$ or conclusion \textbf{(i)} holds. Assume the contrary. Then 
    \[\|f\|_{\mathsf{U}^{2,s}}^{2s} = \sum_{\chi_1, \dots, \chi_s} \id\Big(\sum_{i \in [s]}(-1)^i \chi_i = 0\Big) \prod_{i \in [s]} |\hat{f}(\chi_i)|^2 \geq \se_s(L) v^{2s} \geq 3^{2s},\]
    which would give $\|f\|_{\mathsf{U}^{2,s}} \geq 3$, which is a contradiction.\\

    Hence, $\se_r(L) \geq \frac{\varepsilon^{2r}}{2(4\ell + 4)^r} v^{-2r}$ and $\se_s(L) \leq 9^sv^{-2s}$. Theorem~\ref{longtermstructure} applies with $K = v^{-2}$, $c = \varepsilon^2 / (8\ell + 8)$ and $C = 9$. Hence, there exists a set $T$, $\{-1,0,1\}$-spanned by at most $s$ elements, such that 
    $|L \cap T| \geq (\varepsilon/2\ell)^{O(1)} v^{-2}$. Hence,
    \[\sum_{\chi \in T} |\hat{f}(\chi)|^2 \geq \sum_{\chi \in L \cap T} |\hat{f}(\chi)|^2 \geq v^2|L \cap T| \geq (\varepsilon/2\ell)^{O(1)},\]
    giving conclusion \textbf{(ii)}.
\end{proof}


\begin{thebibliography}{9}

    \bibitem{BloomSisask} T.F. Bloom and O. Sisask, \textit{The Kelley–Meka bounds for sets free of three-term arithmetic progressions}, Essent. Number Theory \textbf{2.1} (2023), 15--44.

    \bibitem{ErdosTuran} P. Erdős and P. Turán, \textit{On some sequences of integers}, J. London Math. Soc. \textbf{11} (1936), 261--264.

    \bibitem{GowU4} W. T. Gowers, \textit{A new proof of Szemer\'edi's theorem for arithmetic progressions of length four}, Geom. Funct. Anal. \textbf{8} (1998), 529--551.
    
    
    \bibitem{KelleyMeka} Z. Kelley and R. Meka, \emph{Strong Bounds for 3-Progressions}, in 2023 IEEE 64\tss{th} Annual Symposium on Foundations of Computer Science (FOCS), IEEE, pp. 933--973.

    \bibitem{TightControl2} J. Leng and L. Mili\'cevi\'c, \textit{Structure of sets with tightly controlled energy}, in preparation.
    
    \bibitem{Roth} K. Roth, \textit{On certain sets of integers}, J. London Math. Soc. \textbf{28} (1953), 104--109.

    \bibitem{SSlemma1} N. Sauer, \textit{On the density of families of sets}, J. Combin. Theory Ser. A \textbf{13} (1972), 145--147.

    \bibitem{SSlemma2} S. Shelah, \textit{A combinatorial problem; stability and order for models and theories in infinitary languages}, Pacific J. Math. \textbf{41} (1972), 247--261.

    \bibitem{VCdimension} V. N. Vapnik and A. Ya. Chervonenkis, \textit{On the uniform convergence of relative frequencies of events to their probabilities}, Theory Probab. Appl. \textbf{16} (1971), 264--280.
\end{thebibliography}
\end{document}